\documentclass[11pt,centertags,oneside]{amsart}
\usepackage{amsmath,amssymb,amsthm,mathtools}
\usepackage{mathrsfs}
\usepackage[T1]{fontenc}
\usepackage{charter}
\usepackage{microtype}
\usepackage{enumitem}
\usepackage[hidelinks]{hyperref}
\usepackage{fancyhdr}
\usepackage[a4paper,width=17.0cm,top=2.65cm,bottom=2.65cm]{geometry}

\numberwithin{equation}{section}
\allowdisplaybreaks
\setlist{noitemsep,topsep=3pt,parsep=0pt,partopsep=0pt}
\theoremstyle{plain}
\newtheorem{theorem}{Theorem}[section]

\newtheorem{proposition}[theorem]{Proposition}
\newtheorem{lemma}[theorem]{Lemma}
\theoremstyle{definition}
\newtheorem{definition}[theorem]{Definition}
\theoremstyle{remark}

\newcommand{\dimH}{\dim_{\mathrm H}}
\newcommand{\distH}{d_{\mathrm H}}
\newcommand{\Sing}{\operatorname{Sing}}
\newcommand{\diag}{\operatorname{diag}}
\title[Computable Cantor sets of weighted singular vectors]{Computable Cantor sets of totally irrational weighted singular vectors}
\author{Kangrae Park}
\date{}
\hypersetup{pdftitle={Computable Cantor sets of totally irrational weighted singular vectors},
  pdfauthor={Kangrae Park}}
\makeatletter
\g@addto@macro\@setauthors{%
  \vskip 5pt
  {\centering\small
    Department of Mathematical Sciences, Seoul National University\par
    Correspondence: \href{mailto:kangrae.park@snu.ac.kr}{\texttt{kangrae.park@snu.ac.kr}}\par}}
\usepackage{etoolbox}
\patchcmd{\@maketitle}{\topskip42}{\topskip20}{}{}
\patchcmd{\@maketitle}{\dimen@34}{\dimen@17}{}{}
\makeatother
\begin{document}
\begin{abstract}
For $d\ge2$ and every positive weight vector $w=(w_1,\ldots,w_d)$ with $\sum_jw_j=1$, we construct a compact Cantor set $F$ of totally irrational $w$-singular vectors in every nonempty open box in $\mathbb R^d$. The convergence defining $w$-singularity is uniform on $F$.
The set satisfies $\dimH F\ge\sum_{j=1}^d(1+w_j)^{-1}$. For equal weights, the constructed set has dimension $d^2/(d+1)$, the Hausdorff dimension of the full singular set. For computable weights and rational boxes, we give algorithms to approximate $F$ by finite sets of rational points to any prescribed accuracy, compute a dense sequence of points in $F$, and compute a modulus of uniform convergence on $F$.
\end{abstract}
\maketitle

\section{Introduction and main results}\label{sec:intro}

Fix $d\ge2$ and a weight vector $w=(w_1,\ldots,w_d)$ with $w_j>0$ and $\sum_{j=1}^d w_j=1$. For $t\in\mathbb R$, write $\|t\|=\min_{n\in\mathbb Z}|t-n|$, and, for $x\in\mathbb R^d$ and $Q\ge1$, put
\begin{equation}\label{eq:Delta} \Delta_{x,w}(Q)= \min_{\substack{1\le q\le Q\\q\in\mathbb N}} \max_{1\le j\le d} Q^{w_j}\|qx_j\|. \end{equation}
We call $x$ \emph{$w$-singular} if $\Delta_{x,w}(Q)\to0$ as $Q\to\infty$, and \emph{totally irrational} if $1,x_1,\ldots,x_d$ are linearly independent over $\mathbb Q$. Write $\Sing(w)$ for the set of $w$-singular vectors. For equal weights $w_j=1/d$, write $\Sing(d)$.

Constructions of totally irrational singular vectors go back to Khintchine and Jarn\'ik \cite{Khinchin1926,Jarnik1959}. We ask whether one can explicitly construct a Cantor set of such vectors with large Hausdorff dimension and compute a dense sequence of points in it.

A real number $a$ is \emph{computable} if an algorithm, given $k\ge0$, outputs a rational $a_k$ with $|a-a_k|\le2^{-k}$; such an algorithm is called a \emph{computable name} for $a$. An open box is \emph{rational} if its endpoints are rational.
We write $\dimH$ for Hausdorff dimension. For nonempty compact sets $A,B\subset\mathbb R^d$, their Euclidean Hausdorff distance is
\[ \distH(A,B)=\max\left\{ \sup_{a\in A}\inf_{b\in B}|a-b|,\, \sup_{b\in B}\inf_{a\in A}|a-b| \right\}, \]
where $|\cdot|$ denotes the Euclidean norm.

\begin{theorem}\label{thm:main-A}
Let $d\ge2$ and let $w=(w_1,\ldots,w_d)$ satisfy $w_j>0$ and $\sum_{j=1}^d w_j=1$. For every nonempty open box $U\subset\mathbb R^d$, there is a set $F_{w,U}\subset U$ with the following properties:
\begin{enumerate}[label=(\roman*),leftmargin=1.9em,topsep=3pt]
\item The set $F_{w,U}$ is a compact Cantor set of totally irrational $w$-singular vectors, and
\[ \displaystyle\lim_{Q\to\infty}\sup_{x\in F_{w,U}}\Delta_{x,w}(Q)=0. \]
\item The dimension satisfies
\begin{equation}\label{eq:main-dimension} \dimH F_{w,U}\ge \sum_{j=1}^d\frac1{1+w_j}. \end{equation}
In particular, for $w=(1/d,\ldots,1/d)$,
\[ \dimH F_{w,U}=\frac{d^2}{d+1}. \]
\item If $w$ is computable and $U$ is rational, we can approximate $F_{w,U}$ to any prescribed accuracy. More precisely, for each $k\ge0$, we can compute a nonempty finite set $Z_k\subset\mathbb Q^d$ and an integer $Q_k\ge1$ such that
\[ \distH(Z_k,F_{w,U})\le2^{-k}\displaystyle,\qquad \sup_{x\in F_{w,U}}\Delta_{x,w}(Q)\le2^{-k}\quad(Q\ge Q_k). \]
Thus $k\mapsto Q_k$ is a computable modulus of uniform convergence in (i). We can also compute a dense sequence $(x_n)$ in $F_{w,U}$. That is, given $n,k\ge0$, we can compute a rational vector within Euclidean distance $2^{-k}$ of $x_n$.
The same algorithms work for all computable weights $w$ and rational boxes $U$, given computable names for the entries of $w$ and the rational endpoints of $U$.
\end{enumerate}
\end{theorem}

Schleischitz's recursive series yield totally irrational singular vectors in the unweighted setting with the approximation function $\Phi(Q)=Q^{-\tau}$, where $1/d<\tau<1/(d-1)$ \cite[Theorem~2.2]{Schleischitz2023}. In this construction, total irrationality follows from the prescribed exact order of approximation.
Our construction was motivated by a question about explicit totally irrational singular vectors raised by Nattalie Tamam during her 2025 IHES minicourse \emph{The Geometry of Diverging Orbits}.

Earlier bounds for the Hausdorff dimension of singular vectors include \cite{Baker1977,Rynne1990,Baker1992}. Cheung determined the dimension of $\Sing(2)$ \cite{Cheung2011}, and Cheung--Chevallier proved the general formula \cite{CheungChevallier2016}:
\begin{equation}\label{eq:known-unweighted} \dimH\Sing(d)=\frac{d^2}{d+1}\quad(d\ge2). \end{equation}
For each fixed $b\in\mathbb R\setminus\mathbb Z$, Kim \cite{Kim2025} refined the construction of Cheung and Chevallier and obtained the same dimension formula for a stronger notion of singularity depending on $b$.

For positive weights, write $\rho=\max_jw_j$. Liao--Shi--Solan--Tamam obtained $\dimH\Sing(w)=2-1/(1+\rho)$ in dimension two \cite{LiaoShiSolanTamam2020}. In general dimension, Kim and J.~Park proved the lower bound $d-1/(1+\rho)$ \cite{KimPark2024}, and Yang--Zhu established the matching upper bound \cite{YangZhu2026}. Thus the full weighted singular set has dimension $d-1/(1+\rho)$.
Restricting to totally irrational vectors leaves this dimension unchanged. Indeed, the excluded points lie in a countable union of rational affine hyperplanes, each of dimension $d-1<d-1/(1+\rho)$. This observation alone gives no explicit construction of a Cantor set consisting entirely of totally irrational singular vectors.

In the unweighted setting, Schleischitz \cite[Theorem~2.2]{Schleischitz2022} used a digit construction to obtain the lower bound $d(d-1)^2/(d+1)^2$ for the Hausdorff dimension of a set of singular vectors. A measure-theoretic argument shows that the same lower bound holds for the totally irrational vectors in this set.
Kim and J.~Park \cite[Theorem~1.2]{KimPark2026} used a similar approach for positive weights on affine-spanning common-base integral self-similar sets $K$ satisfying the open set condition. Their digit construction yields a set of $w$-singular vectors, and the associated measure assigns zero mass to every affine hyperplane \cite[Lemma~2.8]{KimPark2026}.
This gives the lower bound $((1-\rho)/(1+\rho))^2\dimH K$ for the Hausdorff dimension of the totally irrational $w$-singular vectors in $K$.

In our construction, every infinite path yields a totally irrational vector. This distinction matters for computability. Since there are only countably many computable points, a set of full Lebesgue measure need not contain any of them. By excluding rational affine hyperplanes in the construction itself, we ensure that every point in the computable dense sequence of Theorem~\ref{thm:main-A}(iii) is totally irrational.

Our lower bound depends on every coordinate of $w$. Its difference from the dimension of the full weighted singular set is given by
\[ d-\frac1{1+\rho}-\sum_{j=1}^d\frac1{1+w_j} =\sum_{j=1}^d\frac{w_j(\rho-w_j)}{(1+w_j)(1+\rho)}\ge0. \]
Equality holds precisely for equal weights. For unequal weights, this comparison does not determine $\dimH F_{w,U}$.

For general background on Diophantine approximation, see \cite{Cassels1957,Schmidt1980,Bugeaud2004,Moshchevitin2010,Beresnevich2017}. The distinction between a fixed Dirichlet improvement and singularity is classical \cite{DavenportSchmidt1970}.
For each fixed weight vector $w$, Shah and Yang \cite[Theorem~1.2]{ShahYang2024} showed that almost every point on a nondegenerate $C^{2d}$ curve in $\mathbb R^d$ admits no improvement of the weighted Dirichlet theorem. Dani's correspondence \cite{Dani1985} relates singular vectors to divergent diagonal trajectories; see also \cite{KleinbockMargulis1998,KleinbockWeiss2008,KadyrovKleinbockLindenstraussMargulis2017,AnGuanMarnatShi2021}.

See \cite{DattaTamam2024} for singularity under multiple weights, \cite{KMWW2025} for weighted uniform approximation and intersections, and \cite{KMW2021} for singular vectors on manifolds and fractals.
The parametric geometry of numbers provides another approach to questions about Hausdorff dimension and Diophantine exponents \cite{DasFishmanSimmonsUrbanski2017,Das2019,SchmidtSummerer2013,Roy2015,Bugeaud2016,MarnatMoshchevitin2020}.
For related work on uniform exponents and Hausdorff dimension in the plane, see \cite{BugeaudCheungChevallier2019}. Weighted transference inequalities are studied in \cite{German2020}. Related results include packing-dimension bounds on fractals \cite{AggarwalGhosh2026} and slow divergence of trajectories associated with weighted singular vectors in $\mathbb R^2$ \cite{Yang2026}.

We construct a tree of integer labels $(q,p)$ representing rational points $p/q$. The tail estimates imply that every infinite path converges to a $w$-singular vector. To prove total irrationality, we combine them with the conditions excluding rational affine hyperplanes (Sections~\ref{sec:construction}--\ref{sec:properties}).
For the dimension bound, we count children in a regular subtree and use separation of distinct children to estimate the mass of Euclidean balls (Section~\ref{sec:dim}). Lemma~\ref{lem:initialization} gives an explicit choice of the initial parameter $N$ for which all three parts of Theorem~\ref{thm:main-A} hold for the same set.

\section{Construction}\label{sec:construction}

We construct a rooted tree in stages, starting with a single vertex, the root, at stage $1$. At stage $i+1$, each vertex at stage $i$ gives rise to finitely many new vertices, its children. Their rational centers lie close to the center of their parent and avoid a prescribed rational affine hyperplane.
Each vertex carries a label $(q,p)$ with $q$ a positive integer and $p\in\mathbb Z^d$. A stage-$i$ vertex is specified by the sequence of $i$ labels from the root to that vertex. We write $v=(q,p)$ to indicate the last label of $v$, and put $y(v)=p/q$ and $y_j(v)=p_j/q$. We call $y(v)$ the center of $v$.

Choose rational numbers $\alpha_0,\rho_0$ with
\[ 0<\alpha_0<\min_jw_j,\quad \max_jw_j<\rho_0<1, \]
and fix an integer $M\ge3$ such that
\begin{equation}\label{eq:M-choice} M(1-\rho_0)>2. \end{equation}
Set
\[ \eta_i=1+\lfloor\log_2(i+1)\rfloor\quad(i\ge1). \]

For $s\ge2$ put $n(s)=1+\lfloor\log_2s\rfloor$, the binary length of $s$. For each $s\ge2$ and $j$, fix a rational $u$ satisfying $w_j\le u\le w_j+1/(2n(s))$ and define
\begin{equation}\label{eq:dyadic-rule} R_j(s)=2^{\lceil n(s)u\rceil+2}. \end{equation}
Given computable names for the $w_j$, a single algorithm can choose $\alpha_0,\rho_0,M$ and, for each $s,j$, the rational $u$. For instance, compute $r\in\mathbb Q$ with $|r-w_j|\le 1/(4n(s))$ and take $u=r+1/(4n(s))$. The integers $R_j(s)$ satisfy
\begin{equation}\label{eq:rounding-bounds} s^{w_j}\le R_j(s)\le64s^{w_j}\quad(1\le j\le d). \end{equation}

Enumerate all $a=(a_0,\ldots,a_d)\in\mathbb Z^{d+1}$ with $(a_1,\ldots,a_d)\ne0$ by increasing $\max_{0\le j\le d}|a_j|$, breaking ties lexicographically. Denote the resulting sequence by $(a^{(i)})$ and put
\[ L_i(x)=a_0^{(i)}+\sum_{j=1}^d a_j^{(i)}x_j. \]
Since the enumeration includes all positive integer multiples of each vector, every rational affine hyperplane occurs infinitely often among the hyperplanes $\{L_i=0\}$. The ordering gives $\max_{0\le j\le d}|a_j^{(i)}|\le i$.

Choose any integer $N\ge2$ with
\[ 2^N\ge1024d(4d+4)^d. \]
Choose rational $u_j$ and integers $e_j$ such that
\[ w_j\le u_j\le w_j+\frac1{2N},\quad e_j=\lceil Nu_j\rceil+2. \]
The root has label $(q_1,p_1)$ given by
\begin{equation}\label{eq:root} q_1=2^{e_1+\cdots+e_d},\quad p_{1,j}=2^{e_1+\cdots+e_{j-1}}\quad(1\le j\le d). \end{equation}
Since $\sum_j e_j\ge N+2d$, this choice ensures
\begin{equation}\label{eq:elementary-root} q_1\ge1024d(4d+4)^d. \end{equation}

The children of a stage-$i$ vertex $v=(q,p)$ are obtained by appending each label $(s,z)\in\mathbb N\times\mathbb Z^d$ satisfying
\begin{equation}\label{eq:child-rule}
  2q\le s\le q^M,\quad \left|\frac{z_j}{s}-\frac{p_j}{q}\right| \le\frac1{2\eta_i qR_j(s)}\quad(1\le j\le d), \quad L_i(z/s)\ne0.
\end{equation}
We keep each label $(q,p)$ in its original form and treat distinct labels as distinct even when they represent the same rational center, since both the denominator range and the approximation bounds in \eqref{eq:child-rule} depend on $q$.
Apply \eqref{eq:child-rule} recursively to every vertex, and let $F_w$ be the set of limits of the centers along infinite paths. We omit $N$ from the notation $F_w$. For computable weights, the set may depend on the given names of the weights. We fix the auxiliary choices independently of the requested approximation accuracy.

If an edge joins $(q,p)$ to $(s,z)$ at stages $i$ and $i+1$, then every path through this edge has a limit $x$ satisfying $\Delta_{x,w}(Q)\le\eta_i^{-1}$ for $q\le Q<s$ by \eqref{eq:branch-approx}. As $\eta_i\to\infty$, this yields $w$-singularity.
For total irrationality, the key point is that if $x$ lay on a rational affine hyperplane, \eqref{eq:tail} would force the centers along the path to lie on that hyperplane from some stage onward. Yet the condition $L_i(z/s)\ne0$ in \eqref{eq:child-rule} excludes each such hyperplane infinitely often.

For any nonempty open box $U$, choose $t\in\mathbb Q^d$ and $c\in\mathbb Q$, $c>0$, with $t+c[0,1]^d\subset U$, and set
\begin{equation}\label{eq:move-to-box} F_{w,U}=t+cF_w. \end{equation}

\section{Properties of the construction}\label{sec:properties}

All results in this section hold for every choice of $N$ in Section~\ref{sec:construction}. The bounds \eqref{eq:rounding-bounds} follow from $0\le n(s)(u-w_j)\le1/2$ and $n(s)-1\le\log_2s<n(s)$, since
\[ s^{w_j}\le2^{n(s)w_j}\le R_j(s) \le2^{n(s)w_j+7/2}\le2^{9/2}s^{w_j}<64s^{w_j}. \]
The ceilings in \eqref{eq:dyadic-rule} are taken over rational numbers. Using $R_j(s)$ in place of $s^{w_j}$ thus allows us to check \eqref{eq:child-rule} by exact rational comparisons, even at the boundary.

Along a path, let $v_i$ be the vertex at stage $i$, with label $(q_i,p_i)$ and center $y_i=y(v_i)=p_i/q_i$.

\begin{lemma}\phantomsection\label{lem:two-children}\label{lem:tail}
\begin{enumerate}[label=(\arabic*),leftmargin=*,topsep=3pt]
\item Every vertex $(q,p)$ at stage $i$ has at least two children. In particular, the two choices $b\in\{i+2,i+3\}$ give children with labels
\begin{equation}\label{eq:witness-children} s=q^M,\quad z=q^{M-1}p+(1,b,b^2,\ldots,b^{d-1}). \end{equation}
Thus every finite path extends to an infinite path.
\item Along every infinite path, the centers $y_i$ converge to a vector $x$. For every $i\ge1$ and $1\le j\le d$,
\begin{equation}\label{eq:tail} |x_j-y_{i,j}| \le\frac1{\eta_i(2^{1+w_j}-1)q_i^{1+w_j}} \le\frac1{\eta_iq_i^{1+w_j}}. \end{equation}
Moreover,
\begin{equation}\label{eq:branch-approx} \Delta_{x,w}(Q)\le\eta_i^{-1}\quad(q_i\le Q<q_{i+1}). \end{equation}
\end{enumerate}
\end{lemma}

\begin{proof}
\noindent\textup{(1)}\enspace We verify \eqref{eq:child-rule} for both labels in \eqref{eq:witness-children}. The powers of $b$ allow us to check the hyperplane condition by evaluating an integer polynomial.
By \eqref{eq:elementary-root} and \eqref{eq:child-rule}, every denominator at stage $i$ satisfies
\[
 q\stackrel{\text{\scriptsize \eqref{eq:child-rule}}}{\ge} 2^{i-1}q_1\stackrel{\text{\scriptsize \eqref{eq:elementary-root}}}{\ge}1024d(4d+4)^d2^{i-1}\ge1024d(i+3)^d.
\]
Indeed, $i+3\le4d+4$ for $i\le4d+1$, and $((i+4)/(i+3))^d\le e^{d/(i+3)}<2$ for $i\ge4d+1$. For $b\in\{i+2,i+3\}$, \eqref{eq:witness-children} gives $2q\le s\le q^M$. By \eqref{eq:M-choice}, \eqref{eq:rounding-bounds}, and $q\ge1024d(i+3)^d$, we have
\[
 \frac{b^{j-1}/q^M}{(2\eta_iqR_j(q^M))^{-1}} =2\eta_iqR_j(q^M)\frac{b^{j-1}}{q^M} \stackrel{\text{\scriptsize \eqref{eq:rounding-bounds}}}{\le}128(i+3)^d q^{1-M(1-w_j)} \stackrel{\text{\scriptsize \eqref{eq:M-choice}}}{\le}128(i+3)^d q^{-1}<1.
\]

Write $a=a^{(i)}$ and put $P_a(T)=\sum_{j=1}^d a_jT^{j-1}$. The nonzero integer polynomial $P_a$ has coefficients of absolute value at most $i$. For $b\in\{i+2,i+3\}$ and $k=\deg P_a$, we have
\[ |P_a(b)|\ge b^k-i\sum_{h=0}^{k-1}b^h =b^k-i\frac{b^k-1}{b-1}>0,\qquad |P_a(b)|\le di(i+3)^{d-1}<q^{M-1}. \]
Thus
\[
 a_0s+\sum_j a_jz_j\stackrel{\text{\scriptsize \eqref{eq:witness-children}}}{=}q^{M-1}\left(a_0q+\sum_j a_jp_j\right)+P_a(b) \not\equiv0\pmod{q^{M-1}}.
\]
Both choices give $L_i(z/s)\ne0$, and the two values of $z_2$ differ by one.

\smallskip
\noindent\textup{(2)}\enspace By \eqref{eq:child-rule} and \eqref{eq:rounding-bounds},
\[ |y_{i+1,j}-y_{i,j}|\le\frac1{2\eta_iq_iq_{i+1}^{w_j}}. \]
Since $q_{i+a}\ge2^aq_i$ and $\eta_i$ is nondecreasing, summing a geometric series gives convergence and
\[
 \sum_{a\ge0}|y_{i+a+1,j}-y_{i+a,j}| \stackrel{\text{\scriptsize \eqref{eq:child-rule}\,\eqref{eq:rounding-bounds}}}{\le}\frac1{2^{1+w_j}\eta_iq_i^{1+w_j}} \sum_{a\ge0}2^{-a(1+w_j)} =\frac1{\eta_i(2^{1+w_j}-1)q_i^{1+w_j}}.
\]
For $q_i\le Q<q_{i+1}$, take $q=q_i$ in \eqref{eq:Delta}. Applying \eqref{eq:tail} at stage $i+1$ gives
\[
 Q^{w_j}\|q_ix_j\| \le q_i q_{i+1}^{w_j}\bigl(|y_{i+1,j}-y_{i,j}|+|x_j-y_{i+1,j}|\bigr) \stackrel{\text{\scriptsize \eqref{eq:tail}}}{\le}\frac1{2\eta_i}+\frac{q_i}{\eta_{i+1}q_{i+1}} \stackrel{\text{\scriptsize \eqref{eq:child-rule}}}{\le}\frac1{\eta_i}.
\]
Taking the maximum over $j$ proves \eqref{eq:branch-approx}.
\end{proof}

\begin{proposition}\label{prop:TI-singular}
Every point of $F_w$ is totally irrational and $w$-singular.
\end{proposition}

\begin{proof}
Singularity follows from \eqref{eq:branch-approx}, since $q_i\to\infty$ and $\eta_i\to\infty$. For total irrationality, suppose that a limit $x$ satisfies
\[ a_0+\sum_{j=1}^d a_jx_j=0 \]
for a nonzero $a=(a_0,\ldots,a_d)\in\mathbb Z^{d+1}$ with $(a_1,\ldots,a_d)\ne0$. Along a path coding $x$, the integers
\[ S_i=a_0q_i+\sum_{j=1}^d a_jp_{i,j} \]
satisfy, by \eqref{eq:tail},
\[
 |S_i|=q_i\left|\sum_{j=1}^d a_j(y_{i,j}-x_j)\right| \stackrel{\text{\scriptsize \eqref{eq:tail}}}{\le}\sum_{j=1}^d\frac{|a_j|}{\eta_iq_i^{w_j}}\longrightarrow0.
\]
Therefore $S_i=0$ for all sufficiently large $i$. The enumeration contains $a,2a,3a,\ldots$, so infinitely many stages $i$ have $a^{(i)}=ka$ for some positive integer $k$ depending on $i$. At any sufficiently late such stage, the condition $L_i(z/s)\ne0$ in \eqref{eq:child-rule} gives
\[ 0\stackrel{\text{\scriptsize \eqref{eq:child-rule}}}{\ne} a_0^{(i)}q_{i+1}+\sum_j a_j^{(i)}p_{i+1,j} =k S_{i+1}=0, \]
a contradiction.
\end{proof}

For $n\ge1$, let $E_n$ be the finite set of centers of all vertices at stage $n$.

\begin{proposition}\label{prop:compact-effective}
The set $F_w$ is a compact Cantor set contained in $(0,1)^d$, and
\begin{equation}\label{eq:effective-Hausdorff} \distH(E_n,F_w)\le\frac{\sqrt d}{2^{n-1}q_1}\qquad(n\ge1). \end{equation}
For computable weights, we make all auxiliary choices by fixed algorithms, regardless of the requested accuracy. We can then compute $E_n$ for each $n$, approximate $F_w$ by finite sets of rational points to any prescribed accuracy, and compute a dense sequence in $F_w$. These algorithms are uniform in $N$ and the given computable names of the weights.
\end{proposition}

\begin{proof}
By Lemma~\ref{lem:two-children}(1), the space of infinite paths is nonempty. It is compact as a closed subset of the product of the finite levels. By \eqref{eq:tail} and $q_n\ge 2^{n-1}q_1$, the limits of two paths agreeing through stage $n$ are at distance at most $2\sqrt d/(2^{n-1}q_1)$ from each other. Thus the map sending each path to its limit is continuous, and its image $F_w$ is compact. For $x\in F_w$ and each $j$, \eqref{eq:root} and \eqref{eq:tail} give
\[
 \frac1{q_1}\stackrel{\text{\scriptsize \eqref{eq:root}}}{\le}\frac{p_{1,j}}{q_1}\stackrel{\text{\scriptsize \eqref{eq:root}}}{\le}\frac14, \quad |x_j-p_{1,j}/q_1| \stackrel{\text{\scriptsize \eqref{eq:tail}}}{\le}\frac1{2(2^{1+w_j}-1)q_1^{1+w_j}}<\frac1{2q_1}.
\]
Consequently, $F_w\subset(0,1)^d$.

Fix $x\in F_w$ and a path coding $x$. At its stage-$i$ vertex $(q,p)$, extend each of the two children in \eqref{eq:witness-children} to an infinite path and denote the limits by $x'$ and $x''$. The two centers have denominator $s=q^M$ and their second coordinates differ by $1/s$. Hence \eqref{eq:tail} gives
\[ |x'_2-x''_2|\stackrel{\text{\scriptsize \eqref{eq:tail}}}{\ge} s^{-1}-\frac2{\eta_{i+1}s^{1+w_2}}>0. \]
At least one of these limits differs from $x$, and both approach $x$ as $i\to\infty$ since the paths agree through stage $i$. Thus $F_w$ has no isolated points.

By Proposition~\ref{prop:TI-singular}, every coordinate of each point of $F_w$ is irrational. Every nonempty connected subset of $F_w$ has connected coordinate projections in $\mathbb R\setminus\mathbb Q$. Each projection is therefore a singleton, so the subset itself is a singleton. Thus $F_w$ is totally disconnected and hence is a compact Cantor set.

By Lemma~\ref{lem:two-children}(1), every stage-$n$ vertex lies on an infinite path, and every point of $F_w$ is the limit of such a path. Thus \eqref{eq:tail} gives \eqref{eq:effective-Hausdorff}, since
\[
 \distH(E_n,F_w) \le\sup_{\text{paths}}\left(\sum_{j=1}^d|x_j-y_{n,j}|^2\right)^{1/2} \stackrel{\text{\scriptsize \eqref{eq:tail}}}{\le}\sqrt d\sup_{\text{paths}}\max_{1\le j\le d} \frac1{\eta_nq_n^{1+w_j}} \le\frac{\sqrt d}{2^{n-1}q_1}.
\]

For computable weights, we compute the root \eqref{eq:root} by choosing $u_j$ as in \eqref{eq:dyadic-rule} with $N$ in place of $n(s)$. For each parent $(q,p)$ at stage $i$, enumerate the integers $2q\le s\le q^M$ and compute the $R_j(s)$. The possible $z_j$ lie in the finite integer intervals
\[ \left\lceil\frac{sp_j}{q}-\frac{s}{2\eta_iqR_j(s)}\right\rceil \le z_j\le \left\lfloor\frac{sp_j}{q}+\frac{s}{2\eta_iqR_j(s)}\right\rfloor. \]
By \eqref{eq:child-rule}, we retain precisely those pairs with $a_0^{(i)}s+\sum_j a_j^{(i)}z_j\ne0$. This computes $E_n$ for every $n$. Given $k\ge0$, choose $n$ with $\sqrt d\le 2^{n-1-k}q_1$ and output $E_n$. Then \eqref{eq:effective-Hausdorff} gives $\distH(E_n,F_w)\le2^{-k}$.
Enumerate all finite paths and extend each by repeatedly taking $b=i+2$ in \eqref{eq:witness-children}. By \eqref{eq:tail} and $q_n\ge2^{n-1}q_1$, the resulting limits form a computable sequence. These extensions are dense in the path space since they include an extension of every finite path. By continuity, their limits are dense in $F_w$.
\end{proof}

\begin{proof}[Proof of Theorem~\ref{thm:main-A}(i) and (iii)]
By Propositions~\ref{prop:TI-singular} and~\ref{prop:compact-effective}, $F_w$ is a compact Cantor set of totally irrational $w$-singular vectors for every admissible $N$. To obtain a bound uniform in $x$, note that \eqref{eq:child-rule} gives $q_i\le q_1^{M^{i-1}}$ along every path.
If $Q\ge q_1^{M^{i-1}}$ and $q_j\le Q<q_{j+1}$, then $j\ge i$. By \eqref{eq:branch-approx}, $\Delta_{x,w}(Q)\le\eta_j^{-1}\le\eta_i^{-1}$ for every $x\in F_w$.

For $t\in\mathbb Q^d$ and $c\in\mathbb Q_{>0}$, choose an integer $a\ge1$ with $at\in\mathbb Z^d$ and $ac\in\mathbb N$. For any integer $1\le q\le Q/a$, the inequality $\|k\theta\|\le k\|\theta\|$ for $k\in\mathbb N$ gives, for each $j$,
\[ Q^{w_j}\|aq(t_j+cx_j)\| \le (ac)Q^{w_j}\|qx_j\| =(ac)a^{w_j}(Q/a)^{w_j}\|qx_j\| \le(ac)a^\rho (Q/a)^{w_j}\|qx_j\|. \]
Since $aq\le Q$, taking the maximum over $j$ and then the minimum over $1\le q\le Q/a$ gives, by \eqref{eq:Delta},
\begin{equation}\label{eq:similarity-Delta} \Delta_{t+cx,w}(Q)\le (ac)a^\rho\Delta_{x,w}(Q/a) \quad(Q\ge a),\quad \rho=\max_jw_j. \end{equation}
For the similarity in \eqref{eq:move-to-box}, combine \eqref{eq:similarity-Delta} with $\Delta_{x,w}(Q/a)\le\eta_i^{-1}$ for $Q/a\ge q_1^{M^{i-1}}$ and $a^\rho\le a$ to obtain
\begin{equation}\label{eq:common-profile} \sup_{x\in F_{w,U}}\Delta_{x,w}(Q)\le\frac{(ac)a}{\eta_i} \qquad(Q\ge a q_1^{M^{i-1}}). \end{equation}
Since $\eta_i\to\infty$, the convergence is uniform. Since $t\in\mathbb Q^d$ and $c\in\mathbb Q_{>0}$, the map $x\mapsto t+cx$ preserves total irrationality. As a homeomorphism, it also maps Cantor sets to Cantor sets. This proves (i).

For rational $U$, we can choose $t,c,a$ by searching for rationals $t_j,c$ with $c>0$ and $t+c[0,1]^d\subset U$, then taking a common denominator for $t_1,\ldots,t_d,c$. For computable $w$ and given $k\ge0$, choose $n$ with $c\sqrt d\le 2^{n-1-k}q_1$. By \eqref{eq:effective-Hausdorff},
\[ Z_k=t+cE_n,\qquad \distH(Z_k,F_{w,U})=c\,\distH(E_n,F_w)\stackrel{\text{\scriptsize \eqref{eq:effective-Hausdorff}}}{\le} 2^{-k}. \]
Let $(y_n)$ be the computable dense sequence in $F_w$ from Proposition~\ref{prop:compact-effective}. Then $x_n=t+cy_n$ defines a computable dense sequence in $F_{w,U}$. Finally, choose $i$ with $\eta_i\ge 2^k(ac)a$ and set $Q_k=a q_1^{M^{i-1}}$. This is computable and satisfies the required bound by \eqref{eq:common-profile}, proving (iii).
\end{proof}

\section{Hausdorff dimension}\label{sec:dim}

We prove the dimension bound \eqref{eq:main-dimension} for all sufficiently large $N$. We select a subtree by imposing an additional condition on the labels. This condition allows us to count the children of each vertex and to bound the distances between their centers from below. The set $F_w$ itself is still defined by \eqref{eq:child-rule}.

For a rank-$r$ lattice, its determinant, dual lattice, and successive minima are taken in its Euclidean span. We use $B(x,R)=\{y:|y-x|\le R\}$ for closed balls, and write $\lambda_1\le\cdots\le\lambda_r$ for the successive minima. Minkowski's second theorem and Mahler's basis bound are used in the forms recalled in \cite[(2.3), (2.5), (2.6)]{FreyerHenk2022}.

\begin{lemma}\label{lem:lattice-toolkit}
Let $\Lambda$ be a rank-$r$ lattice of determinant $\delta$, with $r\ge1$. Put
\[ \kappa_r=r^{2r},\quad G_r=r!(1+2\kappa_r)^r,\quad H_r=4rG_r. \]
Then
\begin{equation}\label{eq:minima-product}
 \frac{\delta}{r!}\le\prod_{j=1}^r\lambda_j(\Lambda) \le r^r\delta,\quad 1\le\lambda_j(\Lambda)\lambda_{r+1-j}(\Lambda^*)\le r^r \quad(1\le j\le r).
\end{equation}
There is a basis $b_1,\ldots,b_r$ of $\Lambda$ with $\lambda_j(\Lambda)\le |b_j|\le r\lambda_j(\Lambda)$ for every $j$. For every ball $B(x,R)$ in the span of $\Lambda$, with $R\ge0$,
\begin{equation}\label{eq:lattice-ball} \#(\Lambda\cap B(x,R)) \le\prod_{j=1}^r\left(1+\frac{2\kappa_rR}{\lambda_j}\right). \end{equation}
In particular, if $0<l\le\lambda_1$ and $R\ge l$, then
\begin{equation}\label{eq:lattice-coarse} \#(\Lambda\cap B(x,R)) \le G_r\left((R/l)^{r-1}+R^r/\delta\right). \end{equation}
If $T\ge\lambda_r$, then
\begin{equation}\label{eq:lattice-harmonic}
 \#\{v\in\Lambda:0<|v|\le T\}\le H_r T^r/\delta,\qquad \sum_{\substack{v\in\Lambda\\0<|v|\le T}}\frac1{|v|} \le H_r\left(\frac{T^{r-1}}{\delta} +\frac{1+\log(T/\lambda_1)}{\lambda_1}\right).
\end{equation}
\end{lemma}

\begin{proof}
The Euclidean unit ball contains $[-1/\sqrt r,1/\sqrt r]^r$ and is contained in $[-1,1]^r$. Minkowski's second theorem therefore gives
\[ \frac{\delta}{r!}\le\prod_{j=1}^r\lambda_j(\Lambda) \le r^{r/2}\delta,\qquad \prod_{j=1}^r\lambda_j(\Lambda^*)\le r^{r/2}\delta^{-1}. \]
For $1\le j\le r$, choose $j$ independent vectors in $\Lambda$ of length at most $\lambda_j(\Lambda)$ and $r+1-j$ independent vectors in $\Lambda^*$ of length at most $\lambda_{r+1-j}(\Lambda^*)$. Their spans cannot be orthogonal, since their dimensions sum to $r+1$. Some inner product is therefore a nonzero integer. By Cauchy--Schwarz, $\lambda_j(\Lambda)\lambda_{r+1-j}(\Lambda^*)\ge1$ for every $j$. Hence
\[
 \lambda_j(\Lambda)\lambda_{r+1-j}(\Lambda^*) \le\prod_{h=1}^r\bigl(\lambda_h(\Lambda)\lambda_{r+1-h}(\Lambda^*)\bigr) \le (r^{r/2}\delta)(r^{r/2}\delta^{-1})=r^r.
\]

Mahler's bound gives a basis $b_1,\ldots,b_r$, ordered by length, with
\[ \lambda_j\le |b_j|\le r\lambda_j, \quad \frac{\prod_{j=1}^r|b_j|}{\delta} \le r^r\frac{\prod_{j=1}^r\lambda_j}{\delta}\le \kappa_r. \]
Let $b_1^*,\ldots,b_r^*$ be the orthogonal vectors obtained from this basis by the Gram--Schmidt process. Then
\[ |b_j^*|=\frac{\delta}{\prod_{h\ne j}|b_h^*|} \ge\frac{\delta}{\prod_{h\ne j}|b_h|} =\frac{\delta|b_j|}{\prod_h|b_h|} \ge\frac{\lambda_j}{\kappa_r}. \]
For $\sum_h n_hb_h\in B(x,R)$, fix $n_r,\ldots,n_{j+1}$ and project onto the line spanned by $b_j^*$. The possible values of $n_j$ lie in an interval of length at most $2R/|b_j^*|$. Counting from $j=r$ down to $1$ gives
\[ \#(\Lambda\cap B(x,R)) \le\prod_{j=1}^r\left(1+\frac{2R}{|b_j^*|}\right) \le\prod_{j=1}^r\left(1+\frac{2\kappa_rR}{\lambda_j}\right). \]
For $R\ge l>0$ and $\lambda_1\ge l$, expanding the product and using \eqref{eq:minima-product} gives
\[
\begin{aligned}
 \prod_{j=1}^r\left(1+\frac{2\kappa_rR}{\lambda_j}\right) &=\sum_{I\subset\{1,\ldots,r\}} \frac{(2\kappa_rR)^{|I|}}{\prod_{j\in I}\lambda_j}\\
 &\stackrel{\text{\scriptsize \eqref{eq:minima-product}}}{\le}(1+2\kappa_r)^r\left(\sum_{h=0}^{r-1}(R/l)^h +\frac{r!R^r}{\delta}\right) \le G_r\left((R/l)^{r-1}+R^r/\delta\right).
\end{aligned}
\]
For \eqref{eq:lattice-harmonic}, put $N(t)=\#\{v\in\Lambda:0<|v|\le t\}$. Expanding \eqref{eq:lattice-ball} and removing the origin gives
\[ N(t)\le\frac{G_r}{r!}\sum_{j=1}^r \frac{t^j}{\lambda_1\cdots\lambda_j} \quad(t\ge\lambda_1). \]
For $T\ge\lambda_r$, \eqref{eq:minima-product} gives, for $1\le j\le r$,
\[
 \frac{T^j}{\lambda_1\cdots\lambda_j} =\frac{T^j\lambda_{j+1}\cdots\lambda_r}{\lambda_1\cdots\lambda_r} \stackrel{\text{\scriptsize \eqref{eq:minima-product}}}{\le}\frac{r!T^r}{\delta}.
\]
For $2\le j\le r$ we also have
\[
 \int_{\lambda_1}^T\frac{t^{j-2}}{\lambda_1\cdots\lambda_j}\,dt \le\frac{T^{j-1}}{(j-1)\lambda_1\cdots\lambda_j} \stackrel{\text{\scriptsize \eqref{eq:minima-product}}}{\le}\frac{r!T^{r-1}}{\delta}.
\]
Consequently $N(T)\le rG_rT^r/\delta$, and partial summation gives
\[
\begin{aligned}
 \sum_{\substack{v\in\Lambda\\0<|v|\le T}}\frac1{|v|} &=\frac{N(T)}T+\int_{\lambda_1}^T\frac{N(t)}{t^2}\,dt\\
 &\le\frac{G_r}{r!}\frac{1+\log(T/\lambda_1)}{\lambda_1} +2(r-1)G_r\frac{T^{r-1}}\delta \le H_r\left(\frac{T^{r-1}}\delta +\frac{1+\log(T/\lambda_1)}{\lambda_1}\right),
\end{aligned}
\]
where $H_r=4rG_r$ suffices for all $r\ge1$.
\end{proof}

\begin{lemma}\label{lem:cone-sieve}
Put $m=d+1$ and
\[ \mathcal P=\{u\in\mathbb R^m:1\le u_0\le2,\ 0\le u_j\le u_0/8 \ (1\le j\le d)\},\quad V=\frac{2^{d+1}-1}{(d+1)8^d}. \]
Let $\mathscr L\subset\mathbb R^m$ be a full-rank lattice of determinant $\delta$ and suppose $\lambda_m(\mathscr L)\le E$. If $m^2E\le1/64$, then
\begin{equation}\label{eq:cone-volume} \left|\delta\#(\mathscr L\cap\mathcal P)-V\right|\le64m^2E. \end{equation}
Let $R_0=3m$ and
\[ A_m=4m\,m!(R_0+2)(1+2m^{2m}R_0)^m. \]
If $E\le1$, then for every integer $J\ge2$,
\begin{equation}\label{eq:divisor-tail}
 \delta\sum_{k>J}\#(\mathscr L\cap(\mathcal P/k)) \le A_m\left[J^{1-m}+E+ E^{m-1}\left(1+\log\left(2+\frac{R_0}{\lambda_1(\mathscr L)}\right)\right)\right].
\end{equation}
Set $J_0=\lfloor64A_m/V\rfloor+1$. If $E\le1$ and
\[ m^2J_0E\le1/64,\qquad 64m^2E\le V/64,\qquad A_m\left[E+E^{m-1}\left(1+\log\left(2+\frac{R_0}{\lambda_1(\mathscr L)}\right)\right)\right] \le V/64, \]
then at least $V/(2\delta)$ points of $\mathscr L\cap\mathcal P$ are primitive.

In particular, suppose a sequence of lattices $(\mathscr L_n)$ satisfies
\[
 \lambda_m(\mathscr L_n)\le \varepsilon_n\longrightarrow0,\quad \log\bigl(2+\lambda_1(\mathscr L_n)^{-1}\bigr)=O(\log n), \quad \varepsilon_n^{m-1}\log n\longrightarrow0.
\]
Then for all sufficiently large $n$, at least one quarter of the points of $\mathscr L_n\cap\mathcal P$ are primitive.
\end{lemma}

\begin{proof}
By Lemma~\ref{lem:lattice-toolkit}, $\mathscr L$ has a basis $b_1,\ldots,b_m$ with $|b_j|\le m\lambda_j(\mathscr L)\le mE$. The fundamental domain
\[ \mathcal D=\left\{\sum_{j=1}^m t_jb_j:-\tfrac12\le t_j<\tfrac12\right\} \subset B(0,m^2E/2) \]
has volume $\delta$. Put $a=m^2E$. The translates $v+\mathcal D$ with $v\in\mathscr L\cap\mathcal P$ lie in the region
\[ 1-a\le u_0\le2+a,\quad -a\le u_j\le u_0/8+9a/8, \]
and their union covers the region
\[ 1+a\le u_0\le2-a,\quad a\le u_j\le u_0/8-9a/8. \]
Indeed, if $u$ lies in the second region, then $B(u,a)\subset\mathcal P$. The unique $v\in\mathscr L$ with $u\in v+\mathcal D$ satisfies $|u-v|\le a/2$, so $v\in\mathcal P$. Writing $V_+(a)$ and $V_-(a)$ for the volumes of these two regions, integration in $u_0$ gives
\[ V_+(a)=\frac{(2+18a)^m-(1+16a)^m}{m8^d},\quad V_-(a)=\frac{(2-18a)^m-(1-16a)^m}{m8^d}. \]
For $0\le a\le1/64$, differentiation gives $0\le V_+'(a)\le18$ and $-18\le V_-'(a)\le0$, since $(2+18a)/8<1$. As $V_+(0)=V_-(0)=V$ and the translates of $\mathcal D$ are disjoint,
\[ V-18a\le V_-(a)\le\delta\#(\mathscr L\cap\mathcal P) \le V_+(a)\le V+18a. \]
This proves \eqref{eq:cone-volume}. Applying it to $k\mathscr L$, of determinant $k^m\delta$, gives for $m^2kE\le1/64$
\begin{equation}\label{eq:small-divisor} \left|\delta\#(\mathscr L\cap(\mathcal P/k))-Vk^{-m}\right| \le64m^2E k^{1-m}. \end{equation}

Write $\lambda_j=\lambda_j(\mathscr L)$. Since $\mathcal P/k\subset B(0,R_0/k)$ and $0\notin\mathcal P/k$, we have $\mathscr L\cap(\mathcal P/k)=\varnothing$ for $k>R_0/\lambda_1$. Expanding \eqref{eq:lattice-ball} and using $\delta\le m!\lambda_1\cdots\lambda_m$ from \eqref{eq:minima-product}, we get
\[
\begin{aligned}
 \delta\sum_{k>J}\#(\mathscr L\cap(\mathcal P/k)) &\mathrel{\mathmakebox[1.65em]{\stackrel{\text{\scriptsize \eqref{eq:lattice-ball}}}{\le}}}\sum_{h=0}^m\binom mh(2\kappa_mR_0)^h \frac{\delta}{\lambda_1\cdots\lambda_h} \sum_{J<k\le R_0/\lambda_1}k^{-h},\\
 \frac{\delta}{\lambda_1\cdots\lambda_h} &\mathrel{\mathmakebox[1.65em]{\stackrel{\text{\scriptsize \eqref{eq:minima-product}}}{\le}}} m!E^{m-h}\quad(0\le h\le m),\\
 \delta\sum_{J<k\le R_0/\lambda_1}1 &\mathrel{\mathmakebox[1.65em]{\le}} R_0\delta/\lambda_1\stackrel{\text{\scriptsize \eqref{eq:minima-product}}}{\le} m!R_0E^{m-1},\\
 \sum_{J<k\le R_0/\lambda_1}k^{-h}
 &\mathrel{\mathmakebox[1.65em]{\le}}\begin{cases}
 1+\log(2+R_0/\lambda_1),&h=1,\\
 J^{1-h}/(h-1),&2\le h\le m.
 \end{cases}
\end{aligned}
\]
Here the empty product is one. Using $E^{m-h}\le E$ for $2\le h<m$ and summing separately for $h=0,1,m$, we obtain
\[
\begin{aligned}
 \delta\sum_{k>J}\#(\mathscr L\cap(\mathcal P/k)) &\le m!\biggl[R_0E^{m-1} +E\sum_{h=2}^{m-1}\binom mh(2\kappa_mR_0)^h\\
 &\quad{}+m(2\kappa_mR_0)E^{m-1} \bigl(1+\log(2+R_0/\lambda_1)\bigr) +(2\kappa_mR_0)^m J^{1-m}\biggr]\\
 &\le A_m\bigl[J^{1-m}+E +E^{m-1}\bigl(1+\log(2+R_0/\lambda_1)\bigr)\bigr].
\end{aligned}
\]
Indeed, $R_0E^{m-1}\le R_0E$, and the binomial theorem gives
\[ m!\left(R_0+\sum_{h=1}^m\binom mh(2\kappa_m R_0)^h\right) \le m!(R_0+1)(1+2\kappa_m R_0)^m\le A_m. \]

Every nonprimitive point belongs to $k\mathscr L$ for some $k\ge2$. We use \eqref{eq:small-divisor} for $2\le k\le J_0$, as $m^2J_0E\le1/64$, and \eqref{eq:divisor-tail} for $k>J_0$. Since $m\ge3$, we have
\[ \sum_{k=2}^\infty k^{-m}<\tfrac14,\qquad \sum_{k=2}^\infty k^{1-m}<1,\qquad A_mJ_0^{1-m}<V/64. \]
The contribution of $k>J_0$ to the count multiplied by $\delta$ is therefore at most $V/64+V/64=V/32$. Subtracting the contributions of all $k\ge2$ from the lower bound in \eqref{eq:cone-volume} gives
\[
\begin{aligned}
 \delta\#\{v\in\mathscr L\cap\mathcal P:v\text{ primitive}\} &\mathrel{\mathmakebox[5.25em]{\stackrel{\text{\scriptsize \eqref{eq:cone-volume}\,\eqref{eq:small-divisor}\,\eqref{eq:divisor-tail}}}{\ge}}} V-64m^2E-\sum_{k=2}^{J_0}(Vk^{-m}+64m^2Ek^{1-m})-V/32\\
 &\mathrel{\mathmakebox[5.25em]{\ge}} V-V/64-V/4-V/64-V/32>V/2.
\end{aligned}
\]
For $\mathscr L_n$, the conditions hold for all sufficiently large $n$, since $\varepsilon_n\to0$ and
\[ \varepsilon_n^{m-1}\bigl(1+\log(2+R_0/\lambda_1(\mathscr L_n))\bigr) =O(\varepsilon_n^{m-1}\log n)\longrightarrow0. \]
By \eqref{eq:cone-volume}, $(\det\mathscr L_n)\#(\mathscr L_n\cap\mathcal P) \le2V$, which gives the proportion $1/4$.
\end{proof}

Recall $\rho=\max_jw_j$, and put
\[ \alpha=\min_jw_j,\quad \mathcal F(q)=\eta_{n(q)}^4. \]
Thus $\eta_i$ depends on the stage $i$, while $\mathcal F(q)$ depends on the binary length $n(q)$ of the denominator. Fix
\[ K=\left\lceil\frac{100d^2}{\alpha_0(1-\rho_0)}\right\rceil+16, \quad \mathcal L(q)=n(q)^K. \]
In particular $K\alpha_0>100d^2$ and $K(1-\rho_0)>100d^2$. For a stage-$i$ parent $v=(q,p)$, put
\begin{equation}\label{eq:proof-scales}
 Q=q\mathcal L(q),\quad r_j(v)=\frac1{64d\eta_i qR_j(Q)},\quad B_j=Qr_j(v),\quad W=Q\prod_{j=1}^d B_j.
\end{equation}
We first count possible extensions of a label $(q,p)$ at stage $i$, whether or not this label occurs in the tree. We call $u=(s,z)\in \mathbb N\times\mathbb Z^d$ a \emph{candidate} for $v$ if
\begin{equation}\label{eq:raw-children} Q\le s\le2Q,\quad 0\le z_j/s-y_j(v)\le r_j(v)/8\quad(1\le j\le d). \end{equation}
\begin{definition}\label{def:regular}
A label $(q,p)$ is \emph{regular} if $\gcd(q,p_1,\ldots,p_d)=1$ and
\begin{equation}\label{eq:weighted-REG}
 a\in\mathbb Z^d,\quad a\cdot p\equiv0\pmod q,\quad |a_j|\le q^{w_j}/\mathcal F(q)\ (1\le j\le d) \quad\Longrightarrow\quad a=0.
\end{equation}
\end{definition}

A vertex is regular or primitive if its label is. Starting at the root, we retain as children of each $v$ precisely its regular candidates. Lemma~\ref{lem:initialization} will show that, for sufficiently large $N$, these choices give a subtree of the tree defined by \eqref{eq:child-rule}. We call it the \emph{regular subtree}.

For a primitive label $v=(q,p)$, define
\[ D_q=\diag(q^{w_1},\ldots,q^{w_d}),\qquad \Gamma_v=D_q(\mathbb Z^d+\mathbb Zp/q),\quad \Gamma_v^*=D_q^{-1}\{a\in\mathbb Z^d:a\cdot p\equiv0\pmod q\}. \]
Guan and Yu \cite[Section~3.1]{GuanYu2019} use the same pair of lattices before rescaling to associate a rational hyperplane with $p/q$. They choose a nonzero integer normal $a$ with $a\cdot p\equiv0\pmod q$ and $|a_j|\le q^{w_j}$ for all $j$.
Regularity in \eqref{eq:weighted-REG} rules out such normals in the smaller box $|a_j|\le q^{w_j}/\mathcal F(q)$. Since $v$ is primitive, $p/q$ has order $q$ modulo $\mathbb Z^d$, so $\det\Gamma_v=\det\Gamma_v^*=1$. For a regular label, \eqref{eq:weighted-REG} and \eqref{eq:minima-product} give
\begin{equation}\label{eq:regular-minima}
 \lambda_1(\Gamma_v^*)\stackrel{\text{\scriptsize \eqref{eq:weighted-REG}}}{\ge}\mathcal F(q)^{-1},\quad \lambda_d(\Gamma_v^*)\stackrel{\text{\scriptsize \eqref{eq:minima-product}}}{\le} d^d\mathcal F(q)^{d-1},\quad \lambda_1(\Gamma_v)\stackrel{\text{\scriptsize \eqref{eq:minima-product}}}{\ge} d^{-d}\mathcal F(q)^{-(d-1)}.
\end{equation}

We count the candidates for a regular parent $v=(q,p)$ under the assumptions $p/q\in[0,1]^d$ and $i\le n(q)$. By \eqref{eq:proof-scales} and \eqref{eq:rounding-bounds},
\begin{equation}\label{eq:X-W-bounds}
 \frac{\mathcal L(q)^{1-w_j}}{4096d\eta_i}\stackrel{\text{\scriptsize \eqref{eq:proof-scales}\,\eqref{eq:rounding-bounds}}}{\le} q^{w_j}B_j \stackrel{\text{\scriptsize \eqref{eq:proof-scales}\,\eqref{eq:rounding-bounds}}}{\le}\frac{\mathcal L(q)^{1-w_j}}{64d\eta_i},\qquad \left(\frac{\mathcal L(q)}{4096d\eta_i}\right)^d\stackrel{\text{\scriptsize \eqref{eq:proof-scales}}}{\le} W \stackrel{\text{\scriptsize \eqref{eq:proof-scales}}}{\le}\left(\frac{\mathcal L(q)}{\eta_i}\right)^d.
\end{equation}
To count primitive candidates, put
\[ \mathcal E(n)=4096d\,m^m\eta_n^5n^{-K(1-\rho_0)}. \]
With $R_0$, $J_0$, and $A_m$ as in Lemma~\ref{lem:cone-sieve}, consider the conditions
\begin{equation}\label{eq:primitive-scale-bounds}
 \begin{gathered}
 m^2J_0\mathcal E(n)\le1/64,\qquad 64m^2\mathcal E(n)\le V/64,\qquad \mathcal E(n)\le1,\\
 A_m\bigl(\mathcal E(n)+(3+R_0m!+Kd)n\mathcal E(n)^d\bigr)\le V/64.
 \end{gathered}
\end{equation}
These hold for all sufficiently large $n$, since $K(1-\rho_0)>100d^2$ and hence $n\mathcal E(n)\to0$.

\begin{lemma}\label{lem:raw-primitive}
Let $v=(q,p)$ be a regular parent at stage $i\le n=n(q)$ with $p/q\in[0,1]^d$. If $n$ satisfies \eqref{eq:primitive-scale-bounds}, then
\[ \left|\frac{\#\{\text{candidates for }v\}}{W}-V\right| \le64m^2 E,\qquad E=4096d\,m^m\eta_i \mathcal F(q)\mathcal L(q)^{-(1-\rho)}\le\mathcal E(n). \]
At least $(V/2)W$ candidates for $v$ are primitive.
\end{lemma}

\begin{proof}
Use the linear map
\[ T_v(s,z)=\left(s/Q,\bigl((z_j-sp_j/q)/B_j\bigr)_{j=1}^d\right). \]
By \eqref{eq:proof-scales} and \eqref{eq:raw-children}, $T_v$ maps the candidates bijectively onto $\mathscr L_v\cap\mathcal P$, where $\mathscr L_v=T_v\mathbb Z^{d+1}$. This lattice has determinant $W^{-1}$ and dual lattice
\[ \mathscr L_v^* =\{(Q(a_0+a\cdot y(v)),B_1a_1,\ldots,B_da_d):(a_0,a)\in\mathbb Z^{d+1}\}. \]
For $(a_0,a)\in\mathbb Z^{d+1}\setminus\{0\}$, we have
\[ Q|a_0+a\cdot y(v)|=\mathcal L(q)|a_0q+a\cdot p|. \]
If $a_0q+a\cdot p\ne0$, the first coordinate of the dual vector has absolute value at least $\mathcal L(q)$. Otherwise $a\ne0$, and \eqref{eq:weighted-REG} gives $|a_j|>q^{w_j}/\mathcal F(q)$ for some $j$. By \eqref{eq:X-W-bounds} and \eqref{eq:minima-product},
\[
\begin{aligned}
 \lambda_1(\mathscr L_v^*) &\mathrel{\mathmakebox[2.05em]{\stackrel{\text{\scriptsize \eqref{eq:weighted-REG}}}{\ge}}}\min\left\{\mathcal L(q),\min_j\frac{q^{w_j}B_j}{\mathcal F(q)}\right\} \stackrel{\text{\scriptsize \eqref{eq:X-W-bounds}}}{\ge}\frac{\mathcal L(q)^{1-\rho}}{4096d\eta_i\mathcal F(q)},\\
 \lambda_{d+1}(\mathscr L_v) &\mathrel{\mathmakebox[2.05em]{\stackrel{\text{\scriptsize \eqref{eq:minima-product}}}{\le}}}\frac{(d+1)^{d+1}}{\lambda_1(\mathscr L_v^*)} \le E.
\end{aligned}
\]
Since $\eta_i\le\eta_n$, $\mathcal F(q)=\eta_n^4$, and $\rho<\rho_0$, we have $E\le\mathcal E(n)$. Thus \eqref{eq:primitive-scale-bounds} gives $m^2E\le1/64$, and \eqref{eq:cone-volume} yields the count of all candidates. Also $E\le1$, so \eqref{eq:minima-product} and \eqref{eq:X-W-bounds} give
\[
 \frac1{m!W}\stackrel{\text{\scriptsize \eqref{eq:minima-product}}}{\le}\prod_{j=1}^m\lambda_j(\mathscr L_v) \le\lambda_1(\mathscr L_v)E^d,\qquad \lambda_1(\mathscr L_v)^{-1}\le m!WE^d\stackrel{\text{\scriptsize \eqref{eq:X-W-bounds}}}{\le} m!n^{Kd}.
\]
Using $\log n\le n$, we deduce
\[ 1+\log\left(2+\frac{R_0}{\lambda_1(\mathscr L_v)}\right) \le 1+\log(2+R_0m!)+Kd\log n\le (3+R_0m!+Kd)n. \]
Since $m-1=d$, the conditions in \eqref{eq:primitive-scale-bounds} ensure that we can apply Lemma~\ref{lem:cone-sieve} to count primitive lattice points. Since $T_v(s,z)\in k\mathscr L_v$ exactly when $k$ divides every coordinate of $(s,z)$, we obtain at least $V/(2\det\mathscr L_v)=(V/2)W$ primitive candidates.
\end{proof}

To bound the number of candidates violating \eqref{eq:weighted-REG}, set
\[
 \begin{aligned}
 C_b&=16G_{d-1}d^{d-1}H_d\bigl((4096d)^d+(4096d)^2 +(4096d)^{2d}d^{d(d-2)}\bigr),\\
 \mathcal B(n)&=C_b\left[(K+1)\eta_n^5n^{1-K(1-\rho_0)} +\eta_n^{1-4(d-1)} +\eta_n^{2+4((d-1)(d-2)-d)}n^{-K(d-2)\alpha_0}\right].
 \end{aligned}
\]
We require two further inequalities,
\begin{equation}\label{eq:count-thresholds} \mathcal B(n)\le V/16,\qquad n^{K\alpha_0}\ge d^d\eta_n^{4d}. \end{equation}
Both hold for all sufficiently large $n$. Indeed, the last term of $\mathcal B(n)$ is $C_b\eta_n^{-6}$ when $d=2$. For $d\ge3$ it tends to zero since $K(d-2)\alpha_0>0$ and $\eta_n=O(\log n)$. The other terms tend to zero since $K(1-\rho_0)>1$ and $\eta_n\to\infty$.

\begin{proposition}\label{prop:good-count}
Let $N(v)$ denote the number of regular candidates for $v$. For every regular parent $v=(q,p)$ at stage $i\le n=n(q)$ with $p/q\in[0,1]^d$, if $n$ satisfies \eqref{eq:primitive-scale-bounds} and \eqref{eq:count-thresholds}, then
\begin{equation}\label{eq:good-count} \frac V4 W\le N(v)\le2VW. \end{equation}
\end{proposition}

\begin{proof}
By Lemma~\ref{lem:raw-primitive}, at least $(V/2)W$ candidates are primitive. We bound the number of candidates that violate \eqref{eq:weighted-REG}. If $(s,z)$ is such a candidate, then some nonzero $a\in\mathbb Z^d$ and $a_0\in\mathbb Z$ satisfy
\[ a_0s+a\cdot z=0,\quad |a_j|\le s^{w_j}/\mathcal F(s). \]
The hyperplane $a_0+a\cdot x=0$ also contains $p/q$. Indeed, \eqref{eq:raw-children} gives $s\le2Q$ and $|p_j/q-z_j/s|\le r_j(v)/8$. Using \eqref{eq:proof-scales} and $Q^{w_j}\le R_j(Q)$ from \eqref{eq:rounding-bounds}, we obtain
\[
 |a_0q+a\cdot p| =q\left|a\cdot\left(\frac pq-\frac zs\right)\right| \stackrel{\text{\scriptsize \eqref{eq:raw-children}}}{\le}\frac q8\sum_{j=1}^d|a_j|r_j(v) \stackrel{\text{\scriptsize \eqref{eq:proof-scales}\,\eqref{eq:rounding-bounds}}}{\le}\frac1{256\eta_i\mathcal F(s)}<1.
\]
Thus $a_0q+a\cdot p=0$ by integrality.

Consider the lattice
\[ \Lambda=\diag(B_1^{-1},\ldots,B_d^{-1}) (\mathbb Z^d+\mathbb Zp/q). \]
Since $p/q$ has order $q$ modulo $\mathbb Z^d$, we have
\[ \det\Lambda=\frac1{q\prod_j B_j}=\frac{\mathcal L(q)}W,\qquad \Lambda^*=\diag(q^{w_1}B_1,\ldots,q^{w_d}B_d)\Gamma_v^*. \]
By \eqref{eq:raw-children}, each candidate $(s,z)$ gives a vector $((z_j-sp_j/q)/B_j)_j\in\Lambda\cap[0,1/4]^d$. Two pairs giving the same vector differ by an integer multiple of $(q,p)$, since $(q,p)$ is primitive. Thus the number of candidates giving any one vector is at most
\[ \left\lfloor\frac Qq\right\rfloor+1=\mathcal L(q)+1\le2\mathcal L(q). \]

When $a_0s+a\cdot z=a_0q+a\cdot p=0$, the vector $\nu=(B_1a_1,\ldots,B_da_d)$ belongs to $\Lambda^*$ and
\[ \sum_{j=1}^d B_ja_j\frac{z_j-sp_j/q}{B_j} =a\cdot z-\frac{s}{q}a\cdot p=0. \]
Hence a candidate violating \eqref{eq:weighted-REG} gives a point of $\Lambda\cap\nu^\perp$ for some $0<|\nu|\le T$, where
\begin{equation}\label{eq:normal-T} T=\frac{\mathcal L(q)}{\eta_i\mathcal F(q)}. \end{equation}
Indeed, $s\le2Q$, $\mathcal F(s)\ge\mathcal F(q)$, \eqref{eq:rounding-bounds}, and \eqref{eq:proof-scales} give
\[
 |\nu|\le\sum_{j=1}^d B_j|a_j| \le\frac1{\mathcal F(s)}\sum_{j=1}^d B_js^{w_j} \stackrel{\text{\scriptsize \eqref{eq:proof-scales}\,\eqref{eq:rounding-bounds}}}{\le}\frac{\mathcal L(q)}{32\eta_i\mathcal F(s)}\le\frac{\mathcal L(q)}{\eta_i\mathcal F(q)}=T.
\]
The description of $\Lambda^*$ gives the isomorphism
\[ \{(a_0,a)\in\mathbb Z^{d+1}:a_0q+a\cdot p=0\} \xrightarrow{\ \sim\ }\Lambda^*,\quad (a_0,a)\longmapsto(B_1a_1,\ldots,B_da_d). \]
Dividing $(a_0,a)$ by the gcd of its entries makes $\nu$ primitive in $\Lambda^*$ without changing $\nu^\perp$ or increasing $|\nu|$. By \eqref{eq:minima-product}, \eqref{eq:regular-minima}, and \eqref{eq:X-W-bounds},
\begin{equation}\label{eq:normalized-minima}
 \begin{aligned}
 \lambda_1(\Lambda^*)&\mathrel{\mathmakebox[4.05em]{\stackrel{\text{\scriptsize \eqref{eq:regular-minima}\,\eqref{eq:X-W-bounds}}}{\ge}}}\frac{\mathcal L(q)^{1-\rho}}{4096d\eta_i\mathcal F(q)},\\
 \lambda_1(\Lambda)^{-1}&\mathrel{\mathmakebox[4.05em]{\stackrel{\text{\scriptsize \eqref{eq:minima-product}}}{\le}}}\lambda_d(\Lambda^*) \stackrel{\text{\scriptsize \eqref{eq:regular-minima}\,\eqref{eq:X-W-bounds}}}{\le}\frac{d^d\mathcal L(q)^{1-\alpha}\mathcal F(q)^{d-1}}{\eta_i}.
 \end{aligned}
\end{equation}
By \eqref{eq:normal-T}, \eqref{eq:normalized-minima}, and \eqref{eq:count-thresholds},
\[
 \frac{\lambda_d(\Lambda^*)}{T} \stackrel{\text{\scriptsize \eqref{eq:normal-T}\,\eqref{eq:normalized-minima}}}{\le} d^d\frac{\mathcal F(q)^d}{\mathcal L(q)^\alpha} \le d^d\frac{\eta_n^{4d}}{n^{K\alpha_0}}\stackrel{\text{\scriptsize \eqref{eq:count-thresholds}}}{\le}1.
\]
Thus \eqref{eq:lattice-harmonic} applies to $\Lambda^*$ and gives
\begin{equation}\label{eq:normal-count}
 \begin{aligned}
 \#\{\nu\in\Lambda^*:0<|\nu|\le T\}&\stackrel{\text{\scriptsize \eqref{eq:lattice-harmonic}}}{\le} H_d T^d\det\Lambda,\\
 \sum_{\substack{\nu\in\Lambda^*\\0<|\nu|\le T}}\frac1{|\nu|} &\stackrel{\text{\scriptsize \eqref{eq:lattice-harmonic}}}{\le} H_d\left(T^{d-1}\det\Lambda+ \frac{1+\log(T/\lambda_1(\Lambda^*))}{\lambda_1(\Lambda^*)}\right).
 \end{aligned}
\end{equation}

For a primitive $\nu\in\Lambda^*$, we have
\[ \det(\Lambda\cap\nu^\perp)=\det(\Lambda)|\nu|. \]
Indeed, there is a vector $b\in\Lambda$ with $\langle\nu,b\rangle=1$ by primitivity. Adjoining $b$ to a basis of $\Lambda\cap\nu^\perp$ gives a basis of $\Lambda$, and the distance from $b$ to $\nu^\perp$ is $1/|\nu|$. To apply \eqref{eq:lattice-coarse} in $\nu^\perp$, note that $\lambda_1(\Lambda\cap\nu^\perp)\ge\lambda_1(\Lambda)$. By \eqref{eq:minima-product} and \eqref{eq:X-W-bounds}, since $\eta_i\le n$ and $K>100d^2$,
\[
 \lambda_1(\Lambda)\stackrel{\text{\scriptsize \eqref{eq:minima-product}}}{\le} d(\det\Lambda)^{1/d} \stackrel{\text{\scriptsize \eqref{eq:X-W-bounds}}}{\le}\frac{4096d^2\eta_i}{\mathcal L(q)^{1-1/d}} \le4096d^2 n^{1-K/2}\le\frac{\sqrt d}4.
\]
Since $[0,1/4]^d\subset B(0,\sqrt d/4)$, \eqref{eq:lattice-coarse} with $l=\lambda_1(\Lambda)$ gives
\begin{equation}\label{eq:one-hyperplane}
 \#\bigl(\Lambda\cap\nu^\perp\cap[0,1/4]^d\bigr) \le G_{d-1}d^{d-1}\left(\frac1{\lambda_1(\Lambda)^{d-2}} +\frac1{|\nu|\det\Lambda}\right).
\end{equation}
Let $N_{\rm bad}(v)$ count all candidates that violate \eqref{eq:weighted-REG}, including nonprimitive ones. Each point counted in \eqref{eq:one-hyperplane} comes from at most $2\mathcal L(q)$ candidates. Summing over primitive $\nu$, enlarging the sum to all nonzero $\nu\in\Lambda^*$ of length at most $T$, and applying \eqref{eq:normal-count}, we obtain
\[
\begin{aligned}
 \frac{N_{\rm bad}(v)}W &\stackrel{\text{\scriptsize \eqref{eq:one-hyperplane}}}{\le} 2G_{d-1}d^{d-1}\! \sum_{\substack{\nu\in\Lambda^*\\0<|\nu|\le T}} \left(\frac{\det\Lambda}{\lambda_1(\Lambda)^{d-2}}+\frac1{|\nu|}\right)\\
 &\stackrel{\text{\scriptsize \eqref{eq:normal-count}}}{\le} 2G_{d-1}d^{d-1}H_d \left[\frac{T^d(\det\Lambda)^2}{\lambda_1(\Lambda)^{d-2}} +T^{d-1}\det\Lambda +\frac{1+\log(T/\lambda_1(\Lambda^*))}{\lambda_1(\Lambda^*)}\right].
\end{aligned}
\]
By \eqref{eq:X-W-bounds}, \eqref{eq:normal-T}, and \eqref{eq:normalized-minima},
\[
 \det\Lambda=\frac{\mathcal L(q)}W \stackrel{\text{\scriptsize \eqref{eq:X-W-bounds}}}{\le}\frac{(4096d\eta_i)^d}{\mathcal L(q)^{d-1}},\qquad \frac{T}{\lambda_1(\Lambda^*)}\stackrel{\text{\scriptsize \eqref{eq:normal-T}\,\eqref{eq:normalized-minima}}}{\le}4096d\,\mathcal L(q)^\rho.
\]
Hence
\[
\begin{aligned}
 \frac{T^d(\det\Lambda)^2}{\lambda_1(\Lambda)^{d-2}} &\mathrel{\mathmakebox[6.25em]{\stackrel{\text{\scriptsize \eqref{eq:X-W-bounds}\,\eqref{eq:normal-T}\,\eqref{eq:normalized-minima}}}{\le}}} (4096d)^{2d}d^{d(d-2)}\eta_i^2\mathcal L(q)^{-(d-2)\alpha} \mathcal F(q)^{(d-1)(d-2)-d},\\
 T^{d-1}\det\Lambda &\mathrel{\mathmakebox[6.25em]{\stackrel{\text{\scriptsize \eqref{eq:X-W-bounds}\,\eqref{eq:normal-T}}}{\le}}} (4096d)^d\eta_i\mathcal F(q)^{-(d-1)},\\
 \frac{1+\log(T/\lambda_1(\Lambda^*))}{\lambda_1(\Lambda^*)} &\mathrel{\mathmakebox[6.25em]{\stackrel{\text{\scriptsize \eqref{eq:normal-T}\,\eqref{eq:normalized-minima}}}{\le}}} 2(4096d)^2\eta_i\mathcal F(q)\mathcal L(q)^{-(1-\rho)}(1+\log\mathcal L(q)).
\end{aligned}
\]
Using $\eta_i\le\eta_n$, $\mathcal F(q)=\eta_n^4$, $\mathcal L(q)=n^K$, and $1+\log\mathcal L(q)\le(K+1)n$, we obtain
\[ \frac{N_{\rm bad}(v)}W\le\mathcal B(n)\stackrel{\text{\scriptsize \eqref{eq:count-thresholds}}}{\le} V/16 \]
by the definition of $C_b$ and \eqref{eq:count-thresholds}. Together with Lemma~\ref{lem:raw-primitive} and \eqref{eq:primitive-scale-bounds}, this gives
\[
\begin{aligned}
 \frac{N(v)}W&\ge\frac{\#\{\text{primitive candidates for }v\}}W -\frac{N_{\rm bad}(v)}W\ge\frac V2-\frac V{16}\ge\frac V4,\\
 \frac{N(v)}W&\le\frac{\#\{\text{candidates for }v\}}W \le V+64m^2\mathcal E(n)\stackrel{\text{\scriptsize \eqref{eq:primitive-scale-bounds}}}{\le}2V.
\end{aligned}
\]
\end{proof}

\begin{lemma}\label{lem:good-separation}
Set $c_{\rm sep}=(8d^{d+1})^{-1}$ and
\[ g_j(v)=c_{\rm sep}Q^{-1-w_j}\mathcal F(2Q)^{-(d-1)}. \]
For any two distinct regular candidates $u=(s,z)$ and $u'=(s',z')$ for $v$, some $j$ satisfies
\[ |y_j(u)-y_j(u')|\ge g_j(v). \]
Suppose in addition that every edge $v\to u$ of the regular subtree satisfies
\begin{equation}\label{eq:good-small-tails} r_j(u)\le r_j(v)/64,\quad r_j(u)\le g_j(v)/64 \quad(1\le j\le d). \end{equation}
Then the centers along each infinite path in this subtree converge. If $x$ is the limit along such a path, then $|x_j-y_j(u)|\le r_j(u)/4$ for every vertex $u$ on it and every $j$. Distinct infinite paths have distinct limits.
\end{lemma}

\begin{proof}
For $u=(s,z)$, the bound on $\lambda_d(\Gamma_u^*)$ in \eqref{eq:regular-minima} gives $d$ linearly independent vectors $a\in\mathbb Z^d$ satisfying
\[ a\cdot z\equiv0\pmod s,\quad |a_j|\le d^d s^{w_j}\mathcal F(s)^{d-1}. \]
For each such $a$, set $a_0=-a\cdot z/s\in\mathbb Z$. The vectors $(a_0,a)$ span $u^\perp$. Since the distinct primitive labels $u,u'$ with positive first coordinate are not proportional, at least one such vector satisfies $a_0s'+a\cdot z'\ne0$. As $Q\le s,s'\le2Q$, we have
\[
 1\le s'\left|\sum_j a_j(y_j(u')-y_j(u))\right| \stackrel{\text{\scriptsize \eqref{eq:regular-minima}}}{\le} 4d^d Q\mathcal F(2Q)^{d-1} \sum_j Q^{w_j}|y_j(u')-y_j(u)|.
\]
If $|y_j(u)-y_j(u')|<g_j(v)$ for every $j$, the right side would be strictly less than
\[ 4d^dQ\mathcal F(2Q)^{d-1}\sum_{j=1}^dQ^{w_j}g_j(v) =4d^{d+1}c_{\rm sep}=\tfrac12<1, \]
a contradiction.

Now assume \eqref{eq:good-small-tails} holds on every edge. Along an infinite path through $u$, the successive displacements in coordinate $j$ starting from $u$ are bounded by $r_j(u)64^{-h}/8$ for $h\ge0$, by \eqref{eq:raw-children}. Thus the centers converge to a point $x$ with
\[
 |x_j-y_j(u)|\stackrel{\text{\scriptsize \eqref{eq:raw-children}\,\eqref{eq:good-small-tails}}}{\le}\frac{r_j(u)}8\sum_{h\ge0}64^{-h} =\frac8{63}r_j(u)<\frac14r_j(u).
\]
For limits $x,x'$ of paths through distinct children $u,u'$ of $v$, choose $j$ with $|y_j(u)-y_j(u')|\ge g_j(v)$. By \eqref{eq:good-small-tails},
\[ |x_j-x'_j| \ge g_j(v)-\frac{r_j(u)+r_j(u')}{4} \stackrel{\text{\scriptsize \eqref{eq:good-small-tails}}}{\ge}\frac{127}{128}g_j(v)>0. \]
At the first stage where two regular paths differ, this inequality shows that their limits are distinct.
\end{proof}

\begin{lemma}\label{lem:initialization}
We can compute an integer $N_*\ge2$ from $d,\alpha_0,\rho_0$ such that every integer $n\ge N_*$ satisfies \eqref{eq:primitive-scale-bounds}, \eqref{eq:count-thresholds}, and
\begin{equation}\label{eq:geometric-thresholds}
 \begin{gathered}
 n^K\ge4096,\quad K\log_2n+2\le n,\quad 2^{(M-1)(n-1)}\ge2n^K,\quad \frac{(16\eta_n^4)^{d-1}}{64d\,c_{\rm sep}\,n^{K\alpha_0}}\le1/64, \\
  2^{\alpha_0(n-1)}\ge n\eta_n^4,\quad \eta_n^4>2^{4d},\quad 2^{n-1}\ge1024d(4d+4)^d,\quad \left(\frac{n^K}{4096d\eta_n}\right)^d\ge8/V.
 \end{gathered}
\end{equation}
For every $N\ge N_*$, the root \eqref{eq:root} is regular and satisfies \eqref{eq:elementary-root}. At each vertex $v=(q,p)$ of the regular subtree at stage $i$, we have $i\le n(q)$, $\mathcal F(2Q)\le16\mathcal F(q)$, and \eqref{eq:good-count} with $N(v)\ge2$. Every edge satisfies \eqref{eq:good-small-tails} and \eqref{eq:child-rule}. In particular, the limit set $G$ of the regular subtree satisfies $G\subset F_w$.
\end{lemma}

\begin{proof}
Suppose first that $N_*$ satisfies the stated conditions, and fix $N\ge N_*$. By \eqref{eq:geometric-thresholds} with $n=N$, $2^N\ge1024d(4d+4)^d$, as required in Section~\ref{sec:construction}. Since $e_j=\lceil Nu_j\rceil+2$ with $0\le N(u_j-w_j)\le1/2$, we have
\[ 2\le e_j-Nw_j\le7/2,\qquad N+2d\le\sum_{h=1}^de_h\le N+7d/2. \]
Thus \eqref{eq:root} gives \eqref{eq:elementary-root}, $n(q_1)\ge N$, and $p_{1,1}=1$, so the root is primitive. Applying \eqref{eq:geometric-thresholds} at $n(q_1)$ gives
\[
 \frac{q_1^{w_j}}{2^{e_j}} \stackrel{\text{\scriptsize \eqref{eq:root}}}{=}2^{w_j\sum_he_h-e_j}<2^{4d}\stackrel{\text{\scriptsize \eqref{eq:geometric-thresholds}}}{<}\mathcal F(q_1).
\]
If $a$ satisfies the hypotheses of \eqref{eq:weighted-REG} at the root, then
\[
 \sum_{j=1}^d a_j2^{e_1+\cdots+e_{j-1}}\stackrel{\text{\scriptsize \eqref{eq:weighted-REG}\,\eqref{eq:root}}}{\equiv}0\pmod{2^{e_1+\cdots+e_d}}, \qquad |a_j|\stackrel{\text{\scriptsize \eqref{eq:weighted-REG}}}{\le} q_1^{w_j}/\mathcal F(q_1)<2^{e_j}.
\]
Reducing modulo $2^{e_1}$ gives $a_1=0$. Once $a_1,\ldots,a_{j-1}$ vanish, divide the congruence by $2^{e_1+\cdots+e_{j-1}}$ and reduce modulo $2^{e_j}$. This gives $a_j=0$, proving regularity.

Consider a vertex $v=(q,p)$ at stage $i$ and a candidate $u=(s,z)$. For $n=n(q)\ge N_*$, we have $q\ge2^{n-1}$ and $\eta_{2n}\le2\eta_n$. Hence \eqref{eq:geometric-thresholds} and \eqref{eq:raw-children} give
\begin{equation}\label{eq:child-scales}
 \begin{gathered}
 n(2Q)\le n+K\log_2n+2\stackrel{\text{\scriptsize \eqref{eq:geometric-thresholds}}}{\le}2n,\qquad \mathcal F(2Q)\le16\mathcal F(q),\\
 2q\stackrel{\text{\scriptsize \eqref{eq:geometric-thresholds}}}{\le} Q\stackrel{\text{\scriptsize \eqref{eq:raw-children}}}{\le} s\stackrel{\text{\scriptsize \eqref{eq:raw-children}}}{\le}2Q=2qn^K\stackrel{\text{\scriptsize \eqref{eq:geometric-thresholds}}}{\le} q^M.
 \end{gathered}
\end{equation}
In particular, $n(s)\ge n(q)+1$. Starting with $n(q_1)\ge N$, we obtain $n(q_i)\ge N+i-1$ along every path in the regular subtree. We verify \eqref{eq:good-small-tails} directly. Since $\mathcal L(s)\ge\mathcal L(q)=n^K$ and $\eta_{i+1}\ge\eta_i$, \eqref{eq:rounding-bounds}, \eqref{eq:proof-scales}, and \eqref{eq:child-scales} give
\[
 \begin{aligned}
 \frac{r_j(u)}{r_j(v)} &\stackrel{\text{\scriptsize \eqref{eq:proof-scales}\,\eqref{eq:rounding-bounds}}}{\le}64\frac qs\left(\frac{Q}{s\mathcal L(s)}\right)^{w_j} \le64(q/s)^{1+w_j}\stackrel{\text{\scriptsize \eqref{eq:child-scales}}}{\le}64n^{-K(1+\alpha_0)}\stackrel{\text{\scriptsize \eqref{eq:geometric-thresholds}}}{\le}\frac1{64},\\
 \frac{r_j(u)}{g_j(v)} &\stackrel{\text{\scriptsize \eqref{eq:proof-scales}\,\eqref{eq:rounding-bounds}}}{\le}\frac{\mathcal F(2Q)^{d-1}}{64d\,c_{\rm sep}} \frac Qs\left(\frac{Q}{s\mathcal L(s)}\right)^{w_j} \stackrel{\text{\scriptsize \eqref{eq:child-scales}}}{\le}\frac{(16\eta_n^4)^{d-1}}{64d\,c_{\rm sep}n^{K\alpha_0}}\stackrel{\text{\scriptsize \eqref{eq:geometric-thresholds}}}{\le}\frac1{64},
 \end{aligned}
\]
where the bounds by $1/64$ follow from \eqref{eq:geometric-thresholds}. By \eqref{eq:root}, $0<y_j(v_1)\le1/4$. For every finite path in the regular subtree from $v_1$ to $v_i$, \eqref{eq:raw-children} and \eqref{eq:good-small-tails} give
\[
 0\stackrel{\text{\scriptsize \eqref{eq:raw-children}}}{\le} y_j(v_i)-y_j(v_1) \stackrel{\text{\scriptsize \eqref{eq:raw-children}\,\eqref{eq:good-small-tails}}}{\le}\frac{r_j(v_1)}8\sum_{h=0}^{i-2}64^{-h} \le\frac8{63}r_j(v_1)<\frac14.
\]
Thus each parent satisfies $p/q\in(0,1)^d$ and $i\le n(q)$. Since $n(q)\ge N_*$, both \eqref{eq:primitive-scale-bounds} and \eqref{eq:count-thresholds} hold, so Proposition~\ref{prop:good-count} applies. Combining \eqref{eq:good-count}, \eqref{eq:X-W-bounds}, and \eqref{eq:geometric-thresholds}, we obtain
\[
 N(v)\stackrel{\text{\scriptsize \eqref{eq:good-count}}}{\ge}\frac V4 W\stackrel{\text{\scriptsize \eqref{eq:X-W-bounds}}}{\ge}\frac V4\left(\frac{n^K}{4096d\eta_n}\right)^d\stackrel{\text{\scriptsize \eqref{eq:geometric-thresholds}}}{\ge}2.
\]

We check \eqref{eq:child-rule} for each edge from $v=(q,p)$ to $u=(s,z)$ in the regular subtree. The denominator bounds are in \eqref{eq:child-scales}. By \eqref{eq:rounding-bounds}, \eqref{eq:proof-scales}, and \eqref{eq:raw-children},
\[
 R_j(s)\stackrel{\text{\scriptsize \eqref{eq:rounding-bounds}}}{\le}64s^{w_j}\stackrel{\text{\scriptsize \eqref{eq:raw-children}\,\eqref{eq:rounding-bounds}}}{\le}128R_j(Q),\qquad \left|\frac{z_j}s-\frac{p_j}q\right| \stackrel{\text{\scriptsize \eqref{eq:raw-children}}}{\le}\frac{r_j(v)}8\stackrel{\text{\scriptsize \eqref{eq:proof-scales}}}{=}\frac1{512d\eta_i qR_j(Q)} \le\frac1{2\eta_i qR_j(s)}.
\]
Finally, apply \eqref{eq:geometric-thresholds} with $n=n(s)$ to get
\[
 |a_j^{(i)}|\le i\le n(s) \stackrel{\text{\scriptsize \eqref{eq:geometric-thresholds}}}{\le}\frac{2^{\alpha_0(n(s)-1)}}{\eta_{n(s)}^4} \le\frac{s^{w_j}}{\mathcal F(s)}\qquad(1\le j\le d).
\]
If $L_i(z/s)=0$, then $\sum_{j=1}^d a_j^{(i)}z_j\equiv0\pmod s$. By \eqref{eq:weighted-REG} for $(s,z)$ this would force $a_1^{(i)}=\cdots=a_d^{(i)}=0$, contrary to the choice of $L_i$. Thus every edge satisfies \eqref{eq:child-rule}, and $G\subset F_w$.

It remains to choose $N_*$ effectively. Put
\[
 B=\left\lceil\max\left\{4096d\,m^m,A_m,J_0,C_b,K,\alpha_0^{-1},V^{-1}\right\}\right\rceil,
 \qquad N_*=2^{B^4}.
\]
For $n\ge N_*$, we have $\log_2 n\le\eta_n$ and $\eta_n\log_2 n\le n$ (the latter holds for $n\ge64$). Thus $\eta_n/n\le B^{-4}$ and $1/\eta_n\le B^{-4}$. Since $K(1-\rho_0),K\alpha_0>100d^2$ and $\eta_n\le n$, we obtain
\[
 \mathcal E(n)\le\frac1n,\qquad
 \mathcal B(n)\le C_b\left(\frac{K+1}{n}+\frac2{\eta_n}\right).
\]
Indeed, the last term in $\mathcal B(n)/C_b$ is $\eta_n^{-6}$ if $d=2$ and is at most $n^{4d^2-K(d-2)\alpha_0}\le1/n$ if $d\ge3$. Substitution gives \eqref{eq:primitive-scale-bounds} and \eqref{eq:count-thresholds}, using $64A_m/V<J_0\le B$ and $4+R_0m!+Kd\le B^2$ for the last inequality in \eqref{eq:primitive-scale-bounds}. For \eqref{eq:geometric-thresholds}, take binary logarithms in the two inequalities involving $M$ and $2^{\alpha_0(n-1)}$, respectively, and use $\log_2(n\eta_n^4)\le5\eta_n$ and $n-1\ge n/2$. The remaining inequalities follow from the same bounds and $n^K/\eta_n\ge n$.
\end{proof}

Fix $N\ge N_*$. We now work in the regular subtree. Let $\mathbb P$ be the probability measure on paths obtained by starting at the root and choosing each successive child with equal probability. Let $V_i$ be the vertex at stage $i$. If $v_1,\ldots,v_i=v$ is the path from the root to $v$, then
\[ \mathbb P(V_i=v)=\prod_{h=1}^{i-1}\frac1{N(v_h)}>0. \]
Let $\mu$ be the distribution of the limit in $G$.

For a vertex $v$, write $[v]$ for the set of limits of paths through $v$. For an open ball $B=B^\circ(x,R)$, define
\[ \mathcal A_i(B)=\{[V_i]\cap B\ne\varnothing\}. \]
These events decrease with $i$ and contain every path whose limit lies in $B$. Thus $\mu(B)\le\mathbb P(\mathcal A_i(B))$ for every $i$.

\begin{lemma}\label{lem:partial-coordinate-count}
Let $v=(q,p)$ be a vertex at stage $i$ and $B=B^\circ(x,R)$. If $J\subset\{1,\ldots,d\}$ has cardinality $k$ and $R\le g_j(v)$ for every $j\in J$, then
\[ \mathbb P(\mathcal A_{i+1}(B)\mid V_i=v)\le C\eta_i^k\mathcal F(q)^{(d-1)(d-k)}\mathcal L(q)^{-k}. \]
The constant is uniform in $v$, $i$, $J$, $x$, and $R$.
\end{lemma}

\begin{proof}
Let $\mathcal C_v(B)$ consist of the children $u$ of $v$ with $[u]\cap B\ne\varnothing$. Since the choice of child is uniform,
\[ \mathbb P(\mathcal A_{i+1}(B)\mid V_i=v)=\frac{\#\mathcal C_v(B)}{N(v)}. \]
For each $u\in\mathcal C_v(B)$, take $x'\in[u]\cap B$. By Lemma~\ref{lem:good-separation} and \eqref{eq:raw-children},
\[
 \begin{aligned}
 |y_j(u)-x_j|&\mathrel{\mathmakebox[2.05em]{\le}} |y_j(u)-x'_j|+R\le r_j(u)/4+R\stackrel{\text{\scriptsize \eqref{eq:good-small-tails}}}{\le} (1+1/256)g_j(v) &&(j\in J),\\
 0\stackrel{\text{\scriptsize \eqref{eq:raw-children}}}{\le} y_j(u)-y_j(v)&\mathrel{\mathmakebox[2.05em]{\stackrel{\text{\scriptsize \eqref{eq:raw-children}}}{\le}}} r_j(v)/8 &&(j\notin J).
 \end{aligned}
\]
For two different children, Lemma~\ref{lem:good-separation} gives $|y_j(u)-y_j(u')|\ge g_j(v)$ in at least one coordinate. Thus the boxes
\[ \prod_{j=1}^d\bigl(y_j(u)-g_j(v)/2,\ y_j(u)+g_j(v)/2\bigr) \]
are disjoint. In coordinate $j$ their union has width $O(g_j(v))$ for $j\in J$ and $O(r_j(v)+g_j(v))$ otherwise. Comparing volumes bounds the number of boxes by a constant times $\prod_{j\notin J}(1+r_j(v)/g_j(v))$. By \eqref{eq:rounding-bounds}, \eqref{eq:proof-scales}, and \eqref{eq:child-scales},
\[
 \frac{r_j(v)}{g_j(v)}\stackrel{\text{\scriptsize \eqref{eq:proof-scales}\,\eqref{eq:rounding-bounds}\,\eqref{eq:child-scales}}}{\asymp_d} \frac{\mathcal L(q)\mathcal F(q)^{d-1}}{\eta_i},\qquad \frac{\mathcal L(q)\mathcal F(q)^{d-1}}{\eta_i}\ge1
\]
since $i\le n(q)$. Using \eqref{eq:X-W-bounds} and \eqref{eq:good-count}, we obtain
\[
\begin{aligned}
 \frac{\#\mathcal C_v(B)}{N(v)} &\stackrel{\text{\scriptsize \eqref{eq:good-count}}}{\ll_d}\frac{\prod_{j\notin J}(1+r_j(v)/g_j(v))}{W}\\
 &\stackrel{\text{\scriptsize \eqref{eq:X-W-bounds}}}{\ll_d}\frac{(\mathcal L(q)\mathcal F(q)^{d-1}/\eta_i)^{d-k}} {\mathcal L(q)^d/\eta_i^d} =\eta_i^k\mathcal F(q)^{(d-1)(d-k)}\mathcal L(q)^{-k}.
\end{aligned}
\]
\end{proof}

\begin{lemma}\label{lem:uniform-stage-growth}
Along every regular path,
\[ \log q_i=Ki\log i+O\bigl(i\log\log(i+3)\bigr). \]
Consequently
\begin{equation}\label{eq:uniform-local-scales}
 \begin{gathered}
 \log\mathcal L(q_i)=K\log i+O(\log\log(i+3)),\qquad -\log g_j(v_i)=(1+w_j)Ki\log i +O\bigl(i\log\log(i+3)\bigr),\\
 \log\eta_i+\log\mathcal F(q_i)=O(\log\log(i+3)).
 \end{gathered}
\end{equation}
The implied constants are uniform over regular paths.
\end{lemma}

\begin{proof}
By \eqref{eq:proof-scales} and \eqref{eq:raw-children}, $q_i n(q_i)^K\le q_{i+1}\le2q_i n(q_i)^K$. Since $n(q)=\log q/\log 2+O(1)$, putting $t_i=\log q_i$ gives
\begin{equation}\label{eq:log-recursion} t_{i+1}-t_i=K\log t_i+O_K(1). \end{equation}
Since $q_{i+1}\ge2q_i$, we have $t_i\gg i$. Choose $C$ sufficiently large that $t_1\le4C$. Then \eqref{eq:log-recursion} gives the induction step
\[
 t_i\le C(i+1)^2\quad\Longrightarrow\quad t_{i+1} \stackrel{\text{\scriptsize \eqref{eq:log-recursion}}}{\le} C(i+1)^2+K\log\bigl(C(i+1)^2\bigr)+O_K(1) \le C(i+2)^2.
\]
Hence
\[
 i\ll t_i\ll(i+1)^2 \Longrightarrow \log t_i\asymp\log(i+2),\qquad t_i\stackrel{\text{\scriptsize \eqref{eq:log-recursion}}}{=}t_1+K\sum_{h<i}\log t_h+O(i) \asymp i\log(i+2).
\]
Substituting $t_h\asymp h\log(h+2)$ into \eqref{eq:log-recursion} gives
\[ t_i\stackrel{\text{\scriptsize \eqref{eq:log-recursion}}}{=}K\sum_{k<i}\bigl(\log k+O(\log\log(k+3))\bigr)+O(i) =Ki\log i+O(i\log\log(i+3)). \]
It follows that $\log\mathcal L(q_i)=K\log i+O(\log\log(i+3))$ and $\log\eta_i+\log\mathcal F(q_i)=O(\log\log(i+3))$. By the formula for $g_j$ in Lemma~\ref{lem:good-separation},
\[
\begin{aligned}
 -\log g_j(v_i) &= (1+w_j)\log\bigl(q_i\mathcal L(q_i)\bigr) +(d-1)\log\mathcal F\bigl(2q_i\mathcal L(q_i)\bigr) -\log c_{\rm sep}\\
 &= (1+w_j)Ki\log i+O\bigl(i\log\log(i+3)\bigr).
\end{aligned}
\]
\end{proof}

\begin{proposition}\label{prop:dimension}
The limit set $G$ of the regular subtree satisfies
\[ \dimH G\ge\sum_{j=1}^d\frac1{1+w_j}. \]
\end{proposition}

\begin{proof}
Fix $x\in\mathbb R^d$ and $0<\varepsilon<1$. For sufficiently small $R>0$, write $B=B^\circ(x,R)$ and put $T=\log(1/R)$. For each coordinate define
\[ m_j(T)=\left\lfloor \frac{(1-\varepsilon)T}{(1+w_j)K\log T} \right\rfloor. \]
For every stage $i\le m_j(T)$, the uniform bounds \eqref{eq:uniform-local-scales} give
\[
 -\log g_j(v_i) \stackrel{\text{\scriptsize \eqref{eq:uniform-local-scales}}}{\le}(1+w_j)Ki\log i+O(i\log\log(i+3)) \le(1-\varepsilon)T +O\!\left(\frac{T\log\log T}{\log T}\right)<T
\]
for sufficiently large $T$, uniformly over all vertices at stage $i$. For the finitely many initial stages the same conclusion holds because there are only finitely many vertices and each $g_j(v_i)>0$. Thus $R\le g_j(v_i)$ for $j\in J_i:=\{1\le j\le d:i\le m_j(T)\}$. Write $k_i=|J_i|$ and abbreviate $\mathcal A_i(B)$ to $\mathcal A_i$. For sufficiently large $i$ with $k_i>0$, Lemma~\ref{lem:partial-coordinate-count} with $J=J_i$ and \eqref{eq:uniform-local-scales} give, uniformly in $v=(q,p)$ at stage $i$,
\[
 \mathbb P(\mathcal A_{i+1}\mid V_i=v)
 \le C\eta_i^{k_i}\mathcal F(q)^{(d-1)(d-k_i)}\mathcal L(q)^{-k_i}
 \stackrel{\text{\scriptsize \eqref{eq:uniform-local-scales}}}{\le}
 \exp\bigl(-k_iK\log i+C'\log\log(i+3)\bigr).
\]
Since $\mathcal A_{i+1}\subset\mathcal A_i$, summing over the vertices at stage $i$ gives
\begin{equation}\label{eq:event-step}
\begin{aligned}
 \mathbb P(\mathcal A_{i+1}) &=\sum_{\substack{v\text{ at stage }i\\{}[v]\cap B\ne\varnothing}}
 \mathbb P(V_i=v)\,\mathbb P(\mathcal A_{i+1}\mid V_i=v)\\
 &\le\exp\bigl(-k_iK\log i+C'\log\log(i+3)\bigr)\mathbb P(\mathcal A_i).
\end{aligned}
\end{equation}
For $k_i=0$ we simply use $\mathbb P(\mathcal A_{i+1})\le\mathbb P(\mathcal A_i)$.

Multiplying \eqref{eq:event-step} up to $\max_jm_j(T)$, using $\mu(B)\le\mathbb P(\mathcal A_i)$ and absorbing the finitely many initial stages into a constant, yields
\[ -\log\mu(B)\ge K\sum_{j=1}^d\sum_{i\le m_j(T)}\log i -O\bigl(\max_jm_j(T)\log\log(\max_jm_j(T)+3)\bigr)-O(1). \]
Here the left side is understood as $+\infty$ when the mass is zero. Since $\sum_{i\le m}\log i=m\log m+O(m)$, the definition of $m_j(T)$ gives
\[
\begin{gathered}
 K\sum_{i\le m_j(T)}\log i  =Km_j(T)\log m_j(T)+O(Km_j(T))  =\frac{(1-\varepsilon)T}{1+w_j} +O\!\left(\frac{T\log\log T}{\log T}\right),\\
 \max_jm_j(T)\log\log\bigl(\max_jm_j(T)+3\bigr) \ll \frac{T\log\log T}{\log T}=o(T).
\end{gathered}
\]
Thus, uniformly in $x$,
\[ \mu(B) \le\exp\left(- (1-\varepsilon)T \sum_{j=1}^d\frac1{1+w_j}+o(T)\right). \]
Given $0<s<\sum_j(1+w_j)^{-1}$, choose $\varepsilon$ so that $(1-\varepsilon)\sum_j(1+w_j)^{-1}>s$. For all sufficiently large $T$, the exponent is then at most $-sT$, uniformly in $x$. Thus $\mu(B^\circ(x,R))\le R^s$. Since $B(x,R)\subset B^\circ(x,2R)$, we obtain $\mu(B(x,R))\le (2R)^s$ for all sufficiently small $R$. The mass distribution principle \cite{Falconer2014} gives $\dimH G\ge s$.
\end{proof}

\begin{proof}[Proof of Theorem~\ref{thm:main-A}(ii)]
For every $N\ge N_*$, Lemma~\ref{lem:initialization}, Proposition~\ref{prop:dimension}, and the similarity \eqref{eq:move-to-box} give
\[ \dimH F_{w,U}\stackrel{\text{\scriptsize \eqref{eq:move-to-box}}}{=}\dimH F_w\ge\dimH G\ge\sum_{j=1}^d\frac1{1+w_j}. \]
For equal weights the lower bound is $d^2/(d+1)$. By part (i), $F_{w,U}\subset\Sing(d)$. The upper bound \eqref{eq:known-unweighted} gives the asserted equality.

For computable $w$ and a rational box $U$, the given names of the weights allow us to choose $\alpha_0,\rho_0$ and $M$ as in Section~\ref{sec:construction}. We compute $N_*$ by Lemma~\ref{lem:initialization} and fix $N=N_*$ independently of the requested accuracy. The algorithms in Section~\ref{sec:properties} use \eqref{eq:child-rule} and need not decide membership in the regular subtree. Thus the same set $F_{w,U}$ satisfies (i)--(iii).
\end{proof}

\section*{Funding}
This work was supported in part by the National Research Foundation of Korea [grant numbers RS-2025-00515082, RS-2025-02293115].

\section*{Acknowledgements}
The author thanks Nattalie Tamam for raising the question that motivated this work during her 2025 IHES minicourse.

ChatGPT and Codex (OpenAI, including GPT-6) contributed substantially to developing, refining, and checking mathematical arguments, including the Hausdorff dimension estimates, and to preparing the manuscript. The author directed and reviewed this work and takes full responsibility for the content of the paper.

\end{document}